\documentclass[12pt,a4paper]{extarticle}
\usepackage[T1]{fontenc}
\usepackage[utf8]{inputenc}
\usepackage{lmodern}
\usepackage[margin=25mm,top=23mm,bottom=24mm]{geometry}
\usepackage{amsmath,amssymb,amsthm}
\usepackage{microtype}
\usepackage[hidelinks]{hyperref}
\newcommand{\notetitle}{From Markov's inequality to Schur's inequality}
\newcommand{\noteauthor}{Tomasz Beberok}
\hypersetup{pdftitle={\notetitle},pdfauthor={\noteauthor},
  pdfkeywords={Markov's inequality, Schur's inequality, Bernstein's inequality}}

\newcommand{\R}{\mathbb R}
\newcommand{\C}{\mathbb C}
\newcommand{\N}{\mathbb N}
\newcommand{\Pol}{\mathcal P}
\newcommand{\Trig}{\mathcal T}
\newcommand{\norm}[1]{\left\lVert #1\right\rVert}
\newtheorem{theorem}{Theorem}[section]
\newtheorem{corollary}[theorem]{Corollary}
\theoremstyle{remark}
\newtheorem*{remark}{Remark}
\begin{document}
\begin{center}
  {\LARGE \notetitle\par}
  \vspace{10pt}
  {\large \noteauthor\par}
  \vspace{5pt}
  {\small\itshape Department of Applied Mathematics, University of Agriculture in Krakow, Poland\par}
  {\small\href{mailto:tomasz.beberok@urk.edu.pl}{ tomasz.beberok@urk.edu.pl }\par}
\end{center}
\vspace{5pt}\hrule\medskip
{\small
\noindent\textbf{Abstract.}
Paul~Nevai asked whether Schur's inequality can be deduced from Markov's inequality by an elementary argument independent of the proofs of Schur's and Bernstein's inequalities. In this note we show that, for each fixed $n \ge 1$, Markov's inequality for polynomials of degree at most $n$ implies Schur's inequality with constant $n$ for polynomials of degree at most $n - 1$. As a consequence, we obtain an elementary proof of the equivalence of the three inequalities.
\par}
\medskip\hrule

\section{Introduction}

The problem of estimating the derivatives of a polynomial in terms of its degree and its norm has been studied extensively since the classical work of Andrei~Markov, Vladimir~Markov and Sergei~Bernstein. Tam\'as~Erd\'elyi and Paul~Nevai in \cite{EN} discuss the early history of the subject.
For further developments in one variable, see \cite{BE} the monograph by Peter~Borwein and Tam\'as~Erd\'elyi and the survey \cite{KNT} by Sergei~Kalmykov, B\'ela~Nagy and Vilmos~Totik.

In several variables, the geometry of the underlying set plays an essential role (see \cite{Kroo} the survey by Andr\'as~Kro\'o).
This is already apparent in the case of convex bodies, as illustrated by the papers of Yannis~Sarantopoulos~\cite{Sarantopoulos} and Miros{\l}aw~Baran~\cite{Baran}, as well as by the joint work of Andr\'as~Kro\'o and Szil\'ard~R\'ev\'esz~\cite{KR}.
We also mention the work of Wies{\l}aw~Paw{\l}ucki and Wies{\l}aw~Ple\'sniak~\cite{PP} on sets with polynomial cusps and that of Len~Bos, Alexander~Brudnyi, Norman~Levenberg and Vilmos~Totik~\cite{BBLT} on tangential Markov inequalities for
transcendental curves.

In \cite{Baran92}, Miros{\l}aw~Baran~ related Bernstein-type inequalities on compact subsets of $\R^N$ with nonempty
interior to Siciak's extremal function. A connection with pluripotential theory also arises in the study of Markov inequalities.
It has long been known that if the pluricomplex Green function of a nonempty compact set $K\subset\C^N$ is H\"older continuous, then $K$ admits a Markov inequality  (see, e.g.,~\cite{Plesniak}, where the condition is stated in terms of Siciak's extremal function).
The converse, a long-standing open problem, was recently proved by Leokadia~Bia{\l}as-Cie\.z and Rafa{\l}~Pierzcha{\l}a~\cite[Theorem~1.6]{BP}.

In this note we return to the classical case of a single interval.
Let $I=[-1,1]$ and let $\norm{\cdot}$ denote the supremum norm on $I$.
For $n=0,1,\ldots$, let $\Pol_n$ denote the space of real algebraic polynomials of degree at most $n$. By Markov's inequality~\cite{Markov}, for every $n \in \N = \{1,2, \ldots\}$ we have
\begin{equation}\label{eq:markov}
  \norm{P'} \le n^2 \norm{P}, \qquad P \in \Pol_n.
\end{equation}
The constant $n^2$ is best possible. Indeed, for the Chebyshev polynomial $T_n$, defined by $T_n(\cos t) = \cos(nt)$, we have $\norm{T_n} = 1$ and $|T_n'(\pm1)| = n^2$.

If $J$ is a closed subinterval of $(-1,1)$, then
$\max_{x\in J} |P'(x)| \le  C_J n \norm{P}$ for every $P \in \Pol_n$,
where $C_J$ depends only on $J$. This follows at once from Bernstein's inequality
\begin{equation}\label{eq:alg-bernstein}
  \sqrt{1-x^2} |P'(x)| \le n\norm{P},\qquad x \in I,\quad P \in \Pol_n.
\end{equation}
At the endpoints, where $|T_n'|$ attains its maximum, this estimate gives no information about $P'$. Nevertheless, in 1914 Marcel~Riesz~\cite{Riesz} used Bernstein's inequality to prove~\eqref{eq:markov} with the best possible constant.

Define $w(x) = \sqrt{1 - x^2}$ for $x \in I$. To deduce~\eqref{eq:markov} from \eqref{eq:alg-bernstein}, it suffices to prove that
$\norm{P'} \le n \norm{w P'}$ for every $P \in \Pol_n$. Since every
$Q \in \Pol_{n-1}$ is the derivative of some $P \in \Pol_n$, the latter inequality is equivalent to Schur's inequality
\begin{equation}\label{eq:schur}
  \norm{Q} \le n \norm{wQ},\qquad Q \in \Pol_{n-1}.
\end{equation}

For the history of~\eqref{eq:schur} and its relation to the work of Marcel~Riesz~\cite{Riesz} and Issai~Schur~\cite{Schur}, see~\cite[pp.~104--106]{Nevai}.
Tam\'as~Erd\'elyi, Michael~I.~Ganzburg and Paul~Nevai in \cite{EGN} extended~\eqref{eq:schur} to entire functions of exponential type.

Let $\norm{\cdot}_{\R}$ denote the supremum norm on $\R$ and let $\Trig_n$ be the space of real trigonometric polynomials of the form
\[
  T(t) = a_0 + \sum_{k=1}^n \bigl(a_k \cos(kt) + b_k \sin(kt) \bigr),
  \qquad t \in \R.
\]
Bernstein's inequality for trigonometric polynomials states that
\begin{equation}\label{eq:bernstein}
  \norm{T'}_{\R} \le n \norm{T}_{\R}, \qquad T \in \Trig_n.
\end{equation}
For $P\in\Pol_n$ let $T(t) = P(\cos t)$. Then $T \in \Trig_n$ and
$T'(t)=-\sin t  P'(\cos t)$. Since $w(\cos t) = |\sin t|$,
we have $\norm{T}_{\R} = \norm{P}$ and $\norm{T'}_{\R} = \norm{w P'}$.
Conversely, every even $T \in \Trig_n$ is of this form, since
$\cos (kt) = T_k(\cos t)$. Thus~\eqref{eq:alg-bernstein} is precisely \eqref{eq:bernstein} for even $T$. In Section~\ref{sec:best} we show that for each fixed $n$,
\eqref{eq:alg-bernstein} implies~\eqref{eq:bernstein} for all $T \in \Trig_n$.

For $P \in \Pol_n$ and $T(t)=P(\cos t)$, it follows from~\eqref{eq:schur} and~\eqref{eq:bernstein} that
\[
  \norm{P'}\le n\norm{wP'} = n \norm{T'}_{\R}
  \le n^2 \norm{T}_{\R} = n^2 \norm{P}.
\]
For $P = T_n$ we have $T(t) = \cos(nt)$ and equality holds throughout.

To estimate $|P'(x)|$ near the endpoints of $I$, in~\cite{Riesz}, Riesz applied the sharper bound to the odd trigonometric polynomial $T'$.
Tam\'as~Erd\'elyi, see \cite{Erdelyi}, applied a Schur-type inequality to prove Videnskii's Markov-type inequality
for trigonometric polynomials on intervals of length less than~$2\pi$.

Paul~Nevai and The Anonymous Referee~\cite[Theorem~2.1]{Nevai} showed that each of the inequalities \eqref{eq:schur} and \eqref{eq:bernstein} can be deduced from the other by a short elementary argument. Thus \eqref{eq:schur} alone implies~\eqref{eq:markov}.

In \cite{Nevai}, Paul~Nevai asked whether~\eqref{eq:schur} could in turn be deduced from~\eqref{eq:markov} by an elementary
argument independent of the proofs of Schur's and Bernstein's inequalities. The purpose of this note is to give an affirmative answer to this question. In fact, we deduce~\eqref{eq:schur} directly from Markov's inequality at one endpoint of $I$.

\begin{theorem}\label{thm:main}
Let $n \in \N$. Assume that
\begin{equation}\label{eq:endpoint}
  |P'(1)| \le n^2 \norm{P} \qquad \text{for every } P \in \Pol_n.
\end{equation}
Then
\[
  \norm{Q} \le n \norm{wQ} \qquad \text{ for every } Q \in \Pol_{n-1}.
\]
\end{theorem}

In Section~\ref{sec:best} we show that, for each fixed $n = 1, 2, \ldots$, \eqref{eq:endpoint} holds for $n$ if and only if it holds for $2n$.

\section{Proof of Theorem~\ref{thm:main}}

For $P \in \Pol_{2n}$ define
\begin{equation}\label{eq:even}
  (EP)(x) = \frac{1+x}{2}  P(x) +  \frac{1-x}{2}  P(-x)
  =\frac{P(x) + P(-x)}2  +  x \,\frac{P(x) - P(-x)}2.
\end{equation}
For $x \in I$, $(EP)(x)$ is a convex combination of $P(x)$ and $P(-x)$, so $\norm{EP}\le\norm{P}$. Since the odd part of $P$ has degree at most $2n - 1$, the last expression in~\eqref{eq:even} shows that $EP$ is even and belongs to $\Pol_{2n}$. Differentiating~\eqref{eq:even} at $x = 1$ gives
\begin{equation}\label{eq:derivative}
  (EP)'(1) = P'(1) + \frac{P(1) - P(-1)}2.
\end{equation}

For $Q \in \Pol_{n-1}$ let $M = \norm{w Q}$. Fix $a \in I$.
As in~\cite{Nevai}, we replace $Q(t)$ by $Q(at)$, a substitution already used by Issai~Schur~\cite{Schur}.
Consider the polynomial
\begin{equation}\label{eq:auxiliary}
  R_a(t) = M^2 - 2 (1 - t^2)  (Q(at))^2, \qquad t \in \R.
\end{equation}
Since $(Q(at))^2$ has degree at most $2 (n - 1)$ in $t$, we have
$R_a \in  \Pol_{2n}$. For $t \in I$,
\[
  0   \le (1-t^2)  (Q(at))^2   \le (1 -  a^2   t^2)   (Q(at))^2   \le M^2.
\]
Hence $|R_a(t)|   \le M^2$ on $I$ and $(ER_a)(1)  =  R_a(1)  =  R_a(-1)  =M^2$.
Thus $\norm{ER_a}  =  \norm{R_a}  =  M^2$ and, by~\eqref{eq:derivative} and~\eqref{eq:auxiliary},
\[
  (ER_a)'(1) = R_a'(1) =  4 (Q(a))^2.
\]
Since $ER_a$ is even, we may write $(ER_a)(t) = P_a( 2t^2 - 1)$ with $P_a  \in  \Pol_n$. Indeed, if $(ER_a)(t) = U_a(t^2)$, take
$P_a(x) = U_a((x+1)/2)$. Since $t\mapsto 2t^2-1$ maps $I$ onto $I$ and has derivative $4$ at $t=1$, we obtain
\[
  \norm{P_a} = \norm{ER_a} = M^2, \qquad 4 P_a'(1) = (ER_a)'(1) = 4 Q(a)^2.
\]
Applying~\eqref{eq:endpoint} to $P_a$ gives
\begin{equation}\label{eq:pointwise}
  (Q(a))^2  =  P_a'(1)     \le n^2   \norm{P_a}   = n^2  M^2.
\end{equation}
Taking the supremum over $a  \in I$, we get $\norm{Q}^2   \le n^2   \norm{wQ}^2$, which proves~\eqref{eq:schur}.\hfill$\square$

\section{The best constants}\label{sec:best}

Let $M_n$, $S_n$, $B_n$ and $C_n$ denote the best constants in \eqref{eq:markov}, \eqref{eq:schur}, \eqref{eq:bernstein} and \eqref{eq:endpoint}, respectively. By the definition of $C_n$, we may replace
$n^2$ by $C_n$ in~\eqref{eq:pointwise}. Thus, for every $Q  \in   \Pol_{n-1}$,
\[
  (Q(a))^2  =  P_a'(1)     \le C_n   \norm{P_a}     =C_n   \norm{wQ}^2,   \qquad a  \in I.
\]
Hence $S_n^2   \le C_n$.

Under the substitution $x=\cos t$, Schur's inequality~\eqref{eq:schur}
takes the form
\[
  \norm{H}_{\R}\le n\max_{t\in\R}|\sin t\,H(t)|,
  \qquad H(t)=Q(\cos t),\quad Q\in\Pol_{n-1}.
\]
Here $H$ is even. To estimate the derivative of an arbitrary
$T\in\Trig_n$, we use the argument of Landau and Fej\'er (cf.~\cite{Nevai}).
Fix $  \theta  \in  \R$ and define
\[
  D_\theta(t)  =  \frac{T(\theta + t) - T(\theta - t)}{2}.
\]
Then $D_\theta$ is odd, $D_\theta'(0) = T'(\theta)$ and
$\norm{D_\theta}_{\R}   \le   \norm{T}_{\R}$. As $D_\theta$ is a linear combination of $\sin t,\ldots,\sin (nt)$ and $\sin (kt)  =  \sin t  U_{k-1}(\cos t)$, where $U_{k-1}$ is the Chebyshev polynomial of the second kind, we can write
\[
  D_\theta(t) = \sin t  Q_\theta(\cos t),
  \qquad Q_\theta  \in  \Pol_{n-1}.
\]
Differentiating at $t = 0$ gives $T'(\theta) = D_\theta'(0) = Q_\theta(1)$.
Since $H(t) = Q_\theta (\cos t)$ is even, we obtain
\[
  \begin{aligned}
    |T'(\theta)| = |Q_\theta(1)|   \le S_n  \norm{wQ_\theta}
                 = S_n  \norm{D_\theta}_{\R}  \le S_n   \norm{T}_{\R}.
  \end{aligned}
\]
Hence $B_n   \le S_n$. In fact, to deduce~\eqref{eq:bernstein} from~\eqref{eq:endpoint}, it suffices to take $Q = Q_\theta$ and
$a = 1$ in~\eqref{eq:pointwise}. This gives $|T'(\theta)|  \le n  \norm{D_\theta}_{\R}  \le n  \norm{T}_{\R}$.

For $P  \in  \Pol_n$ and $T(t) =  P(\cos t)$ we have
\[
  \norm{P'}   \le S_n \norm{wP'} = S_n    \norm{T'}_{\R}
  \le S_n  B_n \norm{P}.
\]
Hence $M_n \le S_nB_n$. Since $C_n  \le M_n$, it follows that
\[
  S_n^2   \le C_n   \le M_n  \le S_n B_n   \le S_n^2.
\]
Thus equality holds throughout. Since $S_n \ge 1$ (take $Q = 1$), we have $B_n = S_n$. Hence
\begin{equation}\label{eq:constants}
  C_n = M_n = S_n^2 = B_n^2,
\end{equation}
which proves the equivalence of \eqref{eq:markov}, \eqref{eq:schur}, \eqref{eq:bernstein} and~\eqref{eq:endpoint} for each fixed $n$.

Finally, assume~\eqref{eq:alg-bernstein}, i.e.,~\eqref{eq:bernstein}
for even $T \in \Trig_n$. Then
$\norm{P'}  \le S_n  \norm{wP'}  \le n S_n \norm{P}$ for every $P \in \Pol_n$.
By~\eqref{eq:constants}, $S_n^2 = M_n  \le n S_n$, whence $B_n = S_n  \le n$.
Thus~\eqref{eq:alg-bernstein} is equivalent to~\eqref{eq:bernstein} for the same $n$.

\begin{corollary}\label{cor:double}
Let $n \in \N$. Then
\[
  C_{2n} = 4C_n, \qquad M_{2n} = 4 M_n,\qquad
  S_{2n} = 2S_n, \qquad B_{2n} = 2 B_n.
\]
In particular, the following statements are equivalent.
\begin{align*}
  \mathrm{(i)} \quad & |P'(1)|  \le (2n)^2  \norm{P}
                  &&\text{for every } P \in \Pol_{2n}.\\
  \mathrm{(ii)} \quad & |Q'(1)|  \le n^2  \norm{Q}
                  &&\text{for every } Q  \in  \Pol_n.
\end{align*}
\end{corollary}

\begin{proof}
To prove that $S_{2n}  \le 2 S_n$, we use a variant of~\eqref{eq:even}.
For $Q \in \Pol_{2n-1}$ and $a \in I$ define
\[
  F_a(t) = \frac{1+t}{2}   Q(at) -  \frac{1-t}{2 }  Q(-at).
\]
Each term on the right-hand side has degree at most $2n$. Since $F_a$ is odd, its degree is at most $2n-1$. Hence we may write $F_a(t) = t V_a (2t^2-1)$ with $V_a \in  \Pol_{n-1}$.
For $t  \in I$ we have $w(t)   \le w(at) = w(-at)$. Consequently, by the triangle inequality,
\[
  w(t) |F_a(t)|    \le w(t)   \max\{|Q(at)|, |Q(- at)|\}  \le  \norm{w Q}.
\]
Since $w(2t^2 - 1) = 2|t| w(t)$ and $t\mapsto 2t^2 - 1$ maps $I$ onto $I$, we obtain
\[
  \norm{wV_a} = \max_{t \in I} 2|t| w(t)  |V_a(2t^2 - 1)|
  =2  \norm{w F_a}.
\]
Thus
\[
  |Q(a)| = |F_a(1)| = |V_a(1)|      \le  \norm{V_a}      \le S_n  \norm{w V_a}
  \le 2 S_n  \norm{w Q}.
\]
Taking the supremum over $a  \in I$, we obtain $\norm{Q}  \le   2 S_n  \norm{w Q}$ for every $Q \in \Pol_{2n-1}$.
Hence $S_{2n}  \le  2 S_n$ and, by~\eqref{eq:constants},
\[
  C_{2n} = S_{2n}^2       \le  4 S_n^2 = 4 C_n.
\]
To prove the reverse inequality, let $Q \in \Pol_n$ and put $P(t) = Q(2t^2-1)$. Then $P \in \Pol_{2n}$ and $\norm{P} = \norm{Q}$. Hence
\[
  4 |Q'(1)| = |P'(1)|       \le C_{2n} \norm{P} = C_{2n}  \norm{Q},
\]
so $4 C_n \le C_{2n}$. This proves $C_{2n} = 4 C_n$, and the remaining identities follow from~\eqref{eq:constants}. In particular,
\[
  C_{2n}   \le (2n)^2  \quad  \Longleftrightarrow\quad C_n        \le n^2,
\]
which proves the equivalence of (i) and (ii).
\end{proof}

\begin{remark}
The inequalities of Markov, Bernstein and Schur remain valid with the same best constants for polynomials with complex coefficients.
Indeed, let $F$ be an algebraic or trigonometric polynomial of degree at most $m$ with complex coefficients. For $\varphi \in  \R$ define
\[
  F_\varphi(t) = \operatorname{Re}    \bigl(e^{i\varphi}  F(t) \bigr),  \qquad t \in  \R.
\]
Then $F_\varphi \in  \Pol_m$ or $F_\varphi  \in  \Trig_m$, respectively.
Since $|F_\varphi|   \le |F|$ and
$F_\varphi' = \operatorname{Re}( e^{i\varphi}  F')$, the assertion follows by applying the corresponding inequality to $F_\varphi$ and using
$|z| =  \max_{\varphi  \in  \R}|\operatorname{Re}(e^{i\varphi} z)|$ for $z \in \C$.
\end{remark}

\medskip
\noindent\textbf{Acknowledgements.}
The author is grateful to Paul Nevai and Tam\'as Erd\'elyi for their stimulating correspondence on this problem. He is particularly indebted to Tam\'as Erd\'elyi for suggesting the reduction to even polynomials of degree at most $2n$. His suggestion led to the proof of Theorem~\ref{thm:main} and was instrumental in proving the implication
$\mathrm{(ii)}  \Rightarrow   \mathrm{(i)}$ in Corollary~\ref{cor:double}.

\medskip
\noindent\textbf{Use of AI.}
The research presented in this paper was carried out without the use of AI tools.

\end{document}